\documentclass[12pt]{article}
\usepackage[left=2cm, right=2cm, top=2.5cm, bottom=2.5cm]{geometry}
\usepackage{amsmath, amssymb, amsthm}
\usepackage{xcolor}
\usepackage{mathtools}
\usepackage{comment}
\usepackage{enumerate}
\mathtoolsset{showonlyrefs=true}

\allowdisplaybreaks

\newtheorem{theorem}{Theorem}[section]
\newtheorem{proposition}[theorem]{Proposition}
\newtheorem{lemma}[theorem]{Lemma}

\theoremstyle{definition}
\newtheorem{definition}[theorem]{Definition}
\newtheorem{remark}[theorem]{Remark}
\newtheorem{example}[theorem]{Example}

\newcommand{\ov}{\overline}

\numberwithin{equation}{section}

\begin{document}

\title{Fractional Moderate Deviations for Symmetric Stable Processes with Critical Potentials}
\author{\sf Yasuhito Nishimori\thanks{Faculty of Education, University of Yamanashi,
    Yamanashi, 400-8510, Japan ({\sf y.nishimori@yamanashi.ac.jp})}\ \ {\rm and}
  Kaneharu Tsuchida\thanks{Department of Mathematics, National Defense Academy,
    Yokosuka, 239-8686, Japan ({\sf tsuchida@nda.ac.jp})}}
\date{}
\maketitle

\begin{abstract}
  In this paper, we establish the moderate deviation principle for
  positive continuous additive functionals under the critical polymer measure.
  We consider a discontinuous homopolymer model driven by
  a symmetric $\alpha$-stable process
  in the weakly transient case ($\alpha < d < 2\alpha$). 
  At the exact critical phase, the macroscopic pinning ceases to occur,
  and the standard Gaussian fluctuations break down. 
    To overcome this fundamental difficulty,
  we do not rely on the spectral expansion of the Feynman--Kac semigroup.
  Instead, we bound the Feynman--Kac functional from both sides:
  from above by the exponential of the principal eigenvalue times
  a factor that grows at most linearly in time,
  uniformly in the starting point,
  and from below through a pointwise lower bound
  for the principal eigenfunction,
  which we derive from the potential theory of Dirichlet forms.
  Combined with the non-analytic fractional scaling
  of the principal eigenvalue obtained from a precise resolvent expansion,
  these bounds identify the limit of the scaled cumulant generating function.
  As a result, we reveal a fractional moderate deviation principle
  whose range of scales is determined by the dimension $d$
  and the stability index $\alpha$, 
  capturing a weaker form of concentration directly from the trajectory
  of the process that can never be observed through
  the macroscopic large deviation principle.
\end{abstract}

\section{Introduction}
In this paper, we study the quantitative behavior of a discontinuous homopolymer model 
described by the trajectory of a symmetric $\alpha$-stable process $\mathbf{M}^{\alpha} = (\mathbb{P}_{x}, X_{t})$ 
on $\mathbb{R}^d$ with $0 < \alpha < 2$. 
The self-interaction of the polymer is modeled by the Feynman--Kac multiplicative functional 
$\exp(\beta A^\nu_t)$, where $\beta \ge 0$ is the inverse temperature and 
$A^\nu_t$ is the positive continuous additive functional (PCAF) associated with a smooth measure $\nu$. 
One of the central interests in polymer models is the pinning phenomenon, 
which characterizes whether the polymer is concentrated 
around the support of the measure. 
Specifically, following Alexander and Sidoravicius \cite{AlexanderSidoravicius2006Pinning},
the polymer is said to be pinned if there exists $\kappa > 0$ such that,
under the polymer measure, the probability that the occupation fraction
$A^\mu_t / t$ exceeds $\kappa$ tends to one as $t \to \infty$
(see Section~2 for the precise definition).

The occurrence of pinning is essentially determined
by the critical inverse temperature $\beta_c \ge 0$, 
which is the threshold for the spectral bound of
the corresponding Schr\"odinger-type operator. 
When the underlying process is recurrent
(for example, $d=1$ and $1 \le \alpha < 2$), 
it is well known that $\beta_c = 0$. 
In this recurrent case, any arbitrary weak attraction ($\beta > 0$) immediately causes 
the polymer to be pinned, making the phase transition trivial. 
In contrast, under the weakly transient case $\alpha < d < 2\alpha$, 
which we assume throughout this paper, the dissipation to infinity competes 
with the attractive potential,
yielding a strictly positive critical inverse temperature $\beta_c > 0$.

For $\beta > \beta_c$, the polymer is strongly pinned,
and a standard large deviation principle (LDP) holds. 
However, at the exact critical phase $\beta = \beta_c$,
the macroscopic pinning no longer occurs, 
and the probability of $A^\mu_t / t > \kappa$ decays exponentially to zero. 
This raises a fundamental question: at the critical point $\beta = \beta_c$, 
does the fluctuation of the polymer completely vanish,
or is there a finer, slower scale $b_t \ll t$ 
that captures a weaker form of concentration before it completely fades away?

In this paper, we answer this question
by establishing a moderate deviation principle (MDP) 
for the critical polymer. Because the standard Gaussian fluctuations 
completely break down at the null-critical phase,
the intrinsic noise scale of the system is governed
by the polynomial decay of the ground state and the self-similarity of the underlying 
symmetric $\alpha$-stable process.
As a result, we obtain a speed $v_t$ and a fractional rate function,
both determined by the dimension $d$ and the stability index $\alpha$. 
To the best of our knowledge, this is the first moderate deviation
result for the critical polymer measure $\mathbb{P}_{x,t}^{\beta_{c}\nu}$
associated with symmetric $\alpha$-stable processes. 
Our main result is stated as follows.

\begin{theorem}\label{thm:main}
  Suppose that $\alpha < d < 2\alpha$.
  Let $\mu$ and $\nu$ be non-zero positive Radon measures 
  in the class $\mathcal{K}_{\infty}^{0}$,
  which consists of Green-tight Kato class measures of 0-order finite energy integral. 
  Let $\beta_c > 0$ be the critical coupling constant for the base potential $\nu$. 
  Let $b_t$ be a positive scaling function such that $\lim_{t\to\infty} b_t/t = 0$. 
  Define the speed function $v_t$ by
  \begin{align}
    v_t = \frac{b_t^{\frac{\alpha}{2\alpha-d}}}{t^{\frac{d-\alpha}{2\alpha-d}}}.
  \end{align}
  Moreover, we assume that the scaling function $b_t$ grows sufficiently fast
  so that the speed function $v_t$ diverges faster than logarithmic order, namely,
  \begin{align}
    \lim_{t\to\infty} \frac{v_t}{\log t} = \infty 
    \quad \left( \text{equivalently, }
    \lim_{t\to\infty} \frac{b_t}{t^{(d-\alpha)/\alpha} (\log t)^{(2\alpha-d)/\alpha}} = \infty \right).
  \end{align}
  Then, for any $x \in \mathbb{R}^d$,
  the law of the scaled additive functional $A^\mu_t / b_t$ 
  under the critical polymer measure $\mathbb{P}^{\beta_c \nu}_{x,t}$ 
  satisfies the moderate deviation principle with speed $v_t$
  and the good rate function $I(y)$ given by
  \begin{align}
    I(y) = 
    \begin{cases}
        c_{\ast} y^{\frac{\alpha}{2\alpha-d}} & (y \ge 0), \\
        \infty & (y < 0),
    \end{cases}
  \end{align}
  where $c_{\ast} > 0$ is the constant given by \eqref{eq:rate-const}. Specifically,
  for any Borel set $\Gamma \subset \mathbb{R}$, it holds that
  \begin{align}
    \begin{aligned}
      -\inf_{y \in \Gamma^o} I(y)
      &\le \liminf_{t\to\infty} \frac{1}{v_t}
        \log{\mathbb{P}^{\beta_c \nu}_{x,t} \left( \frac{A^\mu_t}{b_t} \in \Gamma \right)} \\
      &\le \limsup_{t\to\infty} \frac{1}{v_t}
        \log {\mathbb{P}^{\beta_c \nu}_{x,t} \left( \frac{A^\mu_t}{b_t} \in \Gamma \right)}
        \le -\inf_{y \in \overline{\Gamma}} I(y),
    \end{aligned}
  \end{align}
  where $\Gamma^o$ and $\overline{\Gamma}$ denote
  the interior and the closure of $\Gamma$, respectively.
\end{theorem}
Before proceeding further, let us briefly clarify the hierarchy
of the scales appearing in Theorem \ref{thm:main}.
By the definition of the speed function $v_t$,
the ratio between $v_t$ and $b_t$ can be rewritten as
\begin{align}
\frac{v_t}{b_t} = \left( \frac{b_t}{t} \right)^{\frac{d-\alpha}{2\alpha-d}}.
\end{align}
Since $\alpha < d < 2\alpha$, the exponent is strictly positive.
Combined with the macroscopic vanishing condition $b_t \ll t$
and the assumption $v_t \gg \log t$,
this immediately establishes the strict scale hierarchy:
\begin{align}
\log t \ll v_t \ll b_t \ll t.
\end{align}
This clearly illustrates that our fractional MDP operates
in an intermediate regime, with the speed function $v_t$
(the rate of exponential decay) being strictly slower than the fluctuation scale $b_t$.

This fractional MDP reveals a striking phenomenon 
that cannot be observed at the macroscopic scale. 
As pointed out in the standard large deviation theory (e.g., \cite{Nishimori2013Large}), 
the probability of the macroscopic occupation fraction decays exponentially to zero 
at the critical point $\beta = \beta_c$, which means the polymer is not pinned. 
However, Theorem \ref{thm:main} demonstrates that if we observe the system 
through the specific intermediate scale $b_t$, a weaker form of concentration does exist 
and its fluctuation is governed by the non-Gaussian rate function $I(y)$. 
Furthermore, the admissible scaling functions $b_t$ are bounded below
by $t^{(d-\alpha)/\alpha}$, up to a logarithmic factor,
so that their order depends on the dimension $d$
and the stability index $\alpha$; 
in particular, $b_t$ may be taken smaller than $t^{1/2}$ when $d < 3\alpha/2$
(see Remark \ref{rem:scale}).
This is because at the critical phase (null-criticality), 
the standard Gaussian fluctuations break down. 
Instead, the intrinsic noise scale of the system is governed by the polynomial decay 
of the ground state $h_0(x) \sim |x|^{\alpha-d}$ and the self-similarity 
of the underlying symmetric $\alpha$-stable process.

Let us briefly mention related works. The near-critical and critical behaviors 
of continuous homopolymer models have been extensively studied in recent years. 
For instance, Cranston et al.\
\cite{CranstonKoralovMolchanovVainberg2009Continuous}
and Koralov et al.\ \cite{KoralovMolchanovVainberg2022Near}
investigated the continuous homopolymer model driven by Brownian motion,
providing asymptotic behaviors of the spectral function and the polymer radius 
near the critical temperature. 
Regarding LDP, 
PCAFs without the $\beta$-perturbation have been extensively studied; 
for instance, Takeda \cite{Takeda2003Large} and
Takeda and the second author \cite{TakedaTsuchida2007}
established the LDP for PCAFs associated with Kato class measures
and deeply investigated the analytic properties, 
such as the differentiability, of the corresponding spectral functions. 
Further extensions of the LDP for PCAFs have been established for 
relativistic stable processes \cite{Tsuchida2008Potential}
and for general symmetric Markov processes 
\cite{ChenTsuchida2020Large}. 
Using these foundational insights,
the first author \cite{Nishimori2013Large} established the LDP
for symmetric stable processes with Feynman--Kac functionals
(i.e., with the $\beta$-perturbation)
and applied it to the pinning phenomena of discontinuous homopolymer models.
Specifically, in \cite{Nishimori2013Large},
the critical inverse temperature $\beta_c$ was characterized
using the spectral function, and it was proved that the pinning occurs
for $\beta > \beta_c$, whereas it does not occur for $0 \le \beta \le \beta_c$.

While the macroscopic LDP completely classifies the occurrence
of the pinning phenomena, 
the finer intermediate fluctuations have also attracted attention. 
To establish MDP, 
a standard mathematical framework is 
to evaluate the scaled cumulant generating function via the spectral expansion 
of the Feynman--Kac semigroup and apply the G\"artner--Ellis theorem. 
Following this framework, Gao \cite{Gao2017Long} established
the standard Gaussian MDP 
for unbounded additive functionals of general Markov processes; 
under hypercontractivity, the analytic perturbation theory of linear operators 
can be applied to smoothly expand the principal eigenvalue.
We also mention the work of Chen \cite{Chen2007},
which established MDPs 
for the local times of additive L\'evy processes,
essentially relying on the non-critical setting.
In a different setting, Chen \cite{Chen2001} obtained non-Gaussian
moderate deviations for occupation times of null recurrent Markov
chains under the Darling--Kac condition.

However, at the exact critical phase ($\beta = \beta_c$) considered in our model, 
this classical analytic perturbation theory completely breaks down. 
Because the standard Gaussian fluctuations collapse,
the intrinsic noise scale of the system 
is instead governed by the singular polynomial decay
of the ground state $h_0(x) \sim |x|^{\alpha-d}$ 
and the self-similarity of the underlying symmetric $\alpha$-stable process. 
To overcome this fundamental difficulty,
we do not use the spectral expansion of the Feynman--Kac semigroup.
Instead, we bound the scaled cumulant generating function from both sides.
For the upper bound, we show that the Feynman--Kac functional
grows at most like $(1+t)e^{tC(\theta)}$, uniformly in the starting point.
Here $-C(\theta)$ denotes the principal eigenvalue of
$(-\Delta)^{\alpha/2} - \beta_{c} \nu - \theta \mu$. 
For the lower bound, we use the potential theory of Dirichlet forms
to choose a version of the principal eigenfunction
for which the eigenvalue equation holds at every point,
and we bound this version from below pointwise.
Combining these two bounds with the fractional scaling
of the principal eigenvalue,
which Wada \cite{Wada2022Asymptotic} derived from a precise resolvent expansion,
we can apply the G\"artner--Ellis theorem in this singular setting.
In this way,
we provide a distinct probabilistic description of the critical polymer,
capturing the weaker form of concentration directly
from the trajectory of the process
that can never be observed through the classical LDP.

The organization of this paper is as follows.
In Section 2, we introduce preliminary facts
on the symmetric $\alpha$-stable process,
the Green-tight Kato class measures,
and the corresponding Schr\"odinger-type operators.
In Section 3, we investigate the properties
of the spectral function and recall its fractional asymptotic behavior
around the critical point.
In Section 4, we show that the Feynman--Kac functional
grows at most linearly in time relative to $e^{tC(\theta)}$,
uniformly in the starting point;
in particular, the partition function at the critical point
grows at most linearly.
In Section 5, we study the principal eigenfunction
of the supercritical operator:
we choose a version of it for which the eigenvalue equation
holds at every point, and we bound it from below pointwise.
This yields a lower bound for the Feynman--Kac functional.
Finally, in Section 6, we establish the limit
of the scaled cumulant generating function,
complete the proof of the main theorem
via the G\"artner--Ellis theorem, and give an example.

Let $B(r) = \{y \in \mathbb{R}^{d} : |y| < r\}$
and $\overline{B}(r) = \{y \in \mathbb{R}^{d}: |y| \le r\}$.

\section{Preliminaries}
Let $\mathbf{M}^{\alpha} = (\mathbb{P}_x, X_{t})$ be
the symmetric $\alpha$-stable process on $\mathbb{R}^d$ with $0 < \alpha < 2$.
The generator of $\mathbf{M}^{\alpha}$ is $-(-\Delta)^{\alpha/2}$,
where $(-\Delta)^{\alpha/2}$ denotes the fractional Laplacian;
equivalently,
$\mathbb{E}_{x}\bigl[e^{i\langle \xi, X_{t} - x\rangle}\bigr] = e^{-t|\xi|^{\alpha}}$
for $x, \xi \in \mathbb{R}^{d}$ and $t \ge 0$.
Let $p(t,x,y)$ be the transition density function of $\mathbf{M}^{\alpha}$ and
$G_{\lambda}(x,y)$ its $\lambda$-resolvent kernel: $G_{\lambda}(x,y) := \int_0^{ \infty}
e^{-\lambda t} p(t,x,y) dt$.  
The transition semigroup and the $\lambda$-resolvent are defined by
\begin{align}
\label{eq:20}
  P_{t} f(x) &:= \mathbb{E}_{x}[f(X_{t})] = \int_{\mathbb{R}^{d}}^{ } p(t,x,y) f(y) dy, \\
  G_{\lambda} f(x) &:= \mathbb{E}_{x} \left[ \int_{0}^{\infty } e^{-\lambda t} f(X_{t}) dt \right]
                    = \int_{\mathbb{R}^{d}}^{ } G_{\lambda}(x,y) f(y) dy
\end{align}
for every Borel function $f$ for which their expectations converge absolutely. 

Throughout this paper, we impose the following assumption: 
\begin{align}
  \label{eq:weak-tran}
\alpha < d < 2\alpha.
\end{align}
Under \eqref{eq:weak-tran}, we say that $\mathbf{M}^{\alpha}$ is weakly transient. 
The Dirichlet form $(\mathcal{E}, \mathcal{F})$ generated by
$\mathbf{M}^{\alpha}$ on $L^2(\mathbb{R}^d, dx)$ is given by
\begin{align}
  \mathcal{E}(u, v) = \mathcal{A}(d, \alpha)
  \iint_{\mathbb{R}^d \times \mathbb{R}^d} \frac{(u(x)-u(y))(v(x)-v(y))}{|x-y|^{d+\alpha}} dxdy,
\end{align}
with domain $\mathcal{F} = \{ u \in L^2(\mathbb{R}^d) : \mathcal{E}(u, u) < \infty \}$,
where
\begin{align}
\label{eq:6}
  \mathcal{A}(d,\alpha)
  = \frac{\alpha\, 2^{\alpha-2}\, \Gamma\left(\frac{d+\alpha}{2}\right)}
         {\pi^{d/2}\, \Gamma\left(1-\frac{\alpha}{2}\right)}.
\end{align}
With this constant, $\mathcal{E}(u,u) = \int_{\mathbb{R}^{d}} |\xi|^{\alpha} |\hat{u}(\xi)|^{2}\, d\xi$,
where $\hat{u}(\xi) = (2\pi)^{-d/2} \int_{\mathbb{R}^{d}} e^{-i\langle \xi, x\rangle} u(x)\, dx$.
In the following, we always identify every $u \in \mathcal{F}$
with its quasi-continuous version. Under the condition $\alpha < d$,
let $G(x,y)$ be the Green function of $\mathbf{M}^{\alpha}$, that is,
\begin{align} \label{eq:1}
  G(x,y) := \lim_{\lambda \downarrow 0} G_{\lambda}(x,y)
  = \frac{\mathcal{C}(d,\alpha)}{|x-y|^{d-\alpha}},
\end{align}
where
\begin{align}
\label{eq:7}
  \mathcal{C}(d,\alpha)
  = \frac{\Gamma\left(\frac{d-\alpha}{2}\right)}
         {2^{\alpha}\, \pi^{d/2}\, \Gamma\left(\frac{\alpha}{2}\right)}.
\end{align}

For a non-negative function $f$ or a positive Radon measure $\mu$,
we define the corresponding Green operator and $0$-order potential $U_{0} \mu$ by
\begin{align}
\label{eq:21}
  Gf(x) := \int_{\mathbb{R}^{d}}^{ } G(x,y) f(y) dy,
  \quad
  U_{0} \mu(x) := \int_{\mathbb{R}^{d}}^{ } G(x,y) \mu(dy)
\end{align}

\begin{definition}
  \label{def:GTKato}
A positive Radon measure $\mu$ on $\mathbb{R}^d$ is said to be
in the Green-tight Kato class $\mathcal{K}_{\infty}$ 
if for any $\varepsilon > 0$,
there exist a Borel subset $K \subset \mathbb{R}^d$ with $\mu(K) < \infty$
and a constant $\delta > 0$ such that for all Borel subsets
$B \subset K$ with $\mu(B) < \delta$,
\begin{align}
  \label{eq:GT}
  \sup_{x \in \mathbb{R}^d} \int_{B \cup K^c} G(x, y) \mu(dy) < \varepsilon.
\end{align}  
\end{definition}

\begin{definition}
  \label{def:0-fni}
  A positive Radon measure $\mu$ on $\mathbb{R}^{d}$ is said to be
  of finite $0$-order energy integral, and we write $\mu \in \mathcal{S}_{0}^{(0)}$ if
  \begin{align}
  \label{eq:4}
    \int_{\mathbb{R}^{d}}^{ } |v(x)| \mu(dx) \le c \sqrt{\mathcal{E}(v,v)},
    \quad v \in \mathcal{F} \cap C_{0}(\mathbb{R}^{d}),
  \end{align}
  for some constant $c > 0$. 
\end{definition}

We put $\mathcal{K}_{\infty}^{0} = \mathcal{K}_{\infty} \cap \mathcal{S}_{0}^{(0)}$.

We consider a discontinuous homopolymer model described by the trajectory 
of the symmetric $\alpha$-stable process $\mathbf{M}^{\alpha}$. 
Let $\beta \ge 0$ be the inverse temperature. 
For a measure $\nu \in \mathcal{K}_\infty^0$, 
let $A^\nu_t$ denote the positive continuous additive functional (PCAF)
associated with $\nu$ via the Revuz correspondence.

For a general signed Kato class measure $V$, we denote
by $\{P_{t}^{V}\}_{t \ge 0}$ the Feynman--Kac semigroup generated by
the perturbed form
\begin{align}
\label{eq:27}
  \mathcal{E}^{V}(u,v) := \mathcal{E}(u,v) - \int_{\mathbb{R}^{d}}^{ }
  u(x) v(x) V(dx), 
\end{align}
which is given probabilistically by
\begin{align}
\label{eq:28}
  P_{t}^{V} f(x) &:= \mathbb{E}_{x} \left[ \exp(A_{t}^{V}) f(X_{t}) \right].
\end{align}
It is well known that for any Kato class measure $V$, the semigroup
$\{P_{t}^{V}\}_{t \ge 0}$ is ultracontractive, that is, $P_{t}^{V}$ is a bounded operator
from $L^{2}(\mathbb{R}^{d})$ into $L^{\infty}(\mathbb{R}^{d})$ for every $t > 0$, 
and $P_{t}^{V}$ has a transition density, so it is denoted by $p^{V}(t,x,y)$. 

Under this setting, the partition function $Z_{t}(\beta,x)$ of the homopolymer
can be expressed as
\begin{align}
\label{eq:29}
  Z_{t}(\beta,x) = P_{t}^{\beta \nu} 1(x)
  = \mathbb{E}_{x}\left[ \exp(\beta A_{t}^{\nu}) \right].
\end{align}
We define the weighted probability measure (polymer measure) by
\begin{align}
  \mathbb{P}_{x,t}^{\beta \nu}(d\omega)
  := \frac{\exp(\beta A_t^\nu(\omega))}{Z_{t}(\beta,x)} \mathbb{P}_x(d\omega).
\end{align}
The purpose of this paper is to quantitatively investigate the time evolution 
of another PCAF $A^\mu_t$ associated with
a measure $\mu \in \mathcal{K}_{\infty}^{0}$, 
under the critical polymer measure $\mathbb{P}_{x,t}^{\beta_c \nu}$
at the critical inverse temperature $\beta_c$, 
by establishing the moderate deviation principle (MDP).

For $\beta \ge 0$ and $\theta \in \mathbb{R}$,
let $C(\beta, \theta)$ be the spectral function associated with
the two-parameter Schr\"odinger-type operator
$\mathcal{H}^{\beta, \theta} = (-\Delta)^{\alpha/2} - \beta\nu - \theta\mu$,
which is defined variationally by
\begin{align} \label{eq:2}
  C(\beta, \theta)
  = - \inf \left\{ \mathcal{E}(u,u) - \beta \int_{\mathbb{R}^d} u^2 d\nu
  - \theta \int_{\mathbb{R}^d} u^2 d\mu :
  u \in \mathcal{F}, \int_{\mathbb{R}^{d}} u^2 dx = 1 \right\}.
\end{align}
We define the critical coupling constant for the base potential $\nu$ by
\begin{align} \label{eq:3}
\beta_{c} = \sup \left\{ \beta \ge 0 : C(\beta, 0) = 0 \right\}.
\end{align}

\begin{lemma}[{\cite[Lemma 2.4]{TakedaTsuchida2007}}]
  \label{lem:critical-1}
  If $\mathbf{M}^{\alpha}$ is transient, it holds that $\beta_{c} > 0$. 
\end{lemma}
To mathematically clarify the phase transition of the discontinuous homopolymer, 
let us recall the rigorous definition of the pinning phenomenon. 
According to Alexander and Sidoravicius \cite{AlexanderSidoravicius2006Pinning}, 
the polymer is said to be pinned if there exists $\kappa > 0$ such that
\begin{align}
    \lim_{t\to\infty} \mathbb{P}_{x,t}^{\beta \nu} \left( \frac{A_t^\mu}{t} > \kappa \right) = 1.
\end{align}
Based on the large deviation principle,
the macroscopic pinning was characterized in \cite{Nishimori2013Large}
by means of the spectral function:
the polymer is pinned if and only if $\beta > \beta_c$. 
Therefore, at the exact critical phase $\beta = \beta_c$ considered in this paper, 
the macroscopic pinning does not occur,
and the probability exponentially decays to zero.

On the other hand, 
localization and delocalization describe 
one aspect of the concentration phenomenon through the free energy
of the homopolymer and are defined by
\[
	\mathcal{D} :=
	\{
		\beta \ge 0 
		\, : \,  
		C(\beta , 0) > 0
	\}, 
	\qquad 
	\mathcal{D}' :=
	\{
		\beta \ge 0
		\, : \, 
		C(\beta , 0) = 0
	\} .
\]
We see from \cite[Lemma 3.2]{Nishimori2013Large} that, 
for $\theta _0 (\beta) := \sup \{ \theta \in \mathbb{R} : C(\beta , \theta) = 0\}$, 
\begin{align*}
	0 \le \beta \le \beta _c 
	&\iff 
	\theta _0 (\beta) \ge 0, 
	\\
	\beta > \beta _c 
	&\iff 
	\theta _0 (\beta) < 0 .
\end{align*}
Since $C(\beta , \theta)$ is increasing in $\theta$, 
the phase transition is characterized by the critical inverse temperature $\beta_c$ as follows. 
\begin{proposition}\label{prop:loc}
Let $\alpha < d < 2 \alpha$.  
Then, 
$\mathcal{D} = \{ \beta > \beta _c \}$ and 
$\mathcal{D}' = \{ 0 \le \beta \le \beta_c \}$. 
\end{proposition}
In contrast, 
pinning concerns the geometric behavior of the polymer trajectories 
under the Gibbs measure. 
For homopolymer models based on Brownian motion or random walks, 
the relationship between localization and pinning has been extensively studied. 
For stable-process models, however, this relationship appears to be much less understood.
Proposition \ref{prop:loc} shows that the critical inverse temperature $\beta_c$ is  
also the threshold of the localized and delocalized phases for our stable-process model. 
The moderate deviation principle obtained in this paper yields 
a finer quantitative description of the critical pinning behavior. 
More precisely, for any $\kappa>0$, 
\[
	\mathbb{P} _{x,t}^{\beta_{c} \nu} 
	\left( \frac{A_t^\mu}{b_t} > \kappa \right)
	=
	\exp \left\{
		- c_{\ast} v_t \kappa ^{\frac{\alpha}{2 \alpha - d}}
		(1+o(1))
              \right\} \quad \text{as}\ t \to \infty. 
            \]
This follows from Theorem \ref{thm:main}.

\section{Properties of the Spectral Function}
In what follows, since we strictly fix the base potential at the critical phase
$\beta = \beta_c$, we simply denote the spectral function with respect to
the perturbation $\theta\mu$ as $C(\theta) := C(\beta_c, \theta)$.

The spectral function $C(\theta)$ is given by the variational formula:
\begin{align}
  C(\theta) = - \inf \left\{ \mathcal{Q}^{\beta_c}(u, u) - \theta \int_{\mathbb{R}^d} u^2 d\mu
    : u \in \mathcal{F}, \int_{\mathbb{R}^d} u^2 dx = 1 \right\},
\end{align}
where $\mathcal{Q}^{\beta_c}(u, v) = \mathcal{E}(u, v) - \beta_c \int_{\mathbb{R}^d} u v d\nu$.

According to the $L^p$-independence of the spectral bounds
for symmetric Markov processes established by \cite{takeda2007lp},
this $L^2$-spectral bound completely coincides with
the limit of the logarithmic moment generating function. Namely, we have
\begin{align}
  \label{eq:LMGF}
  C(\theta) = \lim_{t\to\infty} \frac{1}{t} \log
  {\mathbb{E}_x \left[ \exp\left( \beta_c A_t^\nu + \theta A_t^\mu \right) \right]}. 
\end{align}

This profound identification allows us to investigate $C(\theta)$
by using both functional analytic and probabilistic methods simultaneously.
Probabilistically, the expression guarantees that $C(\theta)$ is
monotonically non-decreasing with respect to $\theta$ and is globally non-negative.
On the other hand, $C(\theta)$ is characterized by the variational formula
on the Dirichlet space in functional analysis.

Exploiting this duality, we first determine the exact threshold
where the spectral function starts to become strictly positive.
Let us define the critical perturbation parameter by
\begin{align}
\label{eq:5}
\theta_c = \inf\{\theta \in \mathbb{R} : C(\theta) > 0\}.
\end{align}

\begin{lemma}\label{lem:threshold}
  If $\mathbf{M}^{\alpha}$ is transient, it holds that $\theta_c = 0$.
\end{lemma}
\begin{proof}
  It suffices to show that $C(\theta) = 0$ for all $\theta \le 0$,
  and $C(\theta) > 0$ for all $\theta > 0$. 

First, we consider the case $\theta \le 0$.
By the probabilistic representation \eqref{eq:LMGF},
$C(\theta)$ is non-negative and monotonically non-decreasing.
Since the base operator is tuned to the critical point $\beta_c$,
we have $C(0) = C(\beta_c, 0) = 0$ by definition,
which implies $0 \le C(\theta) \le C(0) = 0$ for all $\theta \le 0$. 

Second, we show that $C(\theta) > 0$ for all $\theta > 0$. 
Let $h_0$ be the ground state of the critical base operator $\mathcal{H}^{\beta_c, 0}$. 
We see from \cite[Section 4]{TakedaTsuchida2007} that 
$h_0$ is strictly positive on $\mathbb{R}^d$. 
To control the null-criticality in the weakly transient case ($\alpha < d < 2\alpha$),
we introduce the $h_0$-transformed quadratic form
$(\mathcal{E}^{h_0}, \mathcal{F}^{h_0})$ on $L^2(\mathbb{R}^d, h_0^2 dx)$
associated with the critical base form $\mathcal{Q}^{\beta_c}$.
The transformation is defined by the identity
\begin{align}
  \mathcal{E}^{h_0}(v, v) = \mathcal{Q}^{\beta_c}(v h_0, v h_0) \quad
  \text{for} \quad v \in \mathcal{F}^{h_0}.
\end{align}
Because the base operator is critical,
the $h_0$-transformed Dirichlet form $\mathcal{E}^{h_0}$ is recurrent. 
Therefore $1$ belongs to the extended Dirichlet space
$\mathcal{F}^{h_0}_{e}$ of $\mathcal{E}^{h_0}$ and
$\mathcal{E}^{h_0}(1,1) = 0$ \cite[Theorem 1.6.3]{FOT}.
Since $h_0$ is continuous and strictly positive, $\mathcal{E}^{h_0}$ is a
regular Dirichlet form on $L^2(\mathbb{R}^d, h_0^2 dx)$, and
\cite[Theorem 2.1.7]{FOT} gives an $\mathcal{E}^{h_0}$-Cauchy sequence
$\{v_n\} \subset \mathcal{F}^{h_0}$ such that $v_n \to 1$
$\mathcal{E}^{h_0}$-q.e. as $n \to \infty$; in particular,
$\{v_n\}$ is an approximating sequence of $1$, so that
$\mathcal{E}^{h_0}(v_n, v_n) \to \mathcal{E}^{h_0}(1,1) = 0$. 
Since $\mathcal{E}^{h_0}$-q.e. is equivalent to $\mathcal{E}$-q.e., and the Kato class measure $\mu$ charges no set of capacity zero, the convergence $v_n \to 1$ holds $\mu$-almost everywhere. 

Let us define the approximating sequence $u_n = v_n h_0 \in \mathcal{F}$. 
Then, the identity of the transformed quadratic form yields $\mathcal{Q}^{\beta_c}(u_n, u_n) = \mathcal{E}^{h_0}(v_n, v_n) \to 0$. 
For any $\theta > 0$, evaluating the perturbed quadratic form along this sequence gives:
\begin{align}
  \mathcal{Q}^{\beta_c}(u_n, u_n) - \theta \int_{\mathbb{R}^d} u_n^2 d\mu
  = \mathcal{E}^{h_0}(v_n, v_n) - \theta \int_{\mathbb{R}^d} v_n^2 h_0^2 d\mu.
\end{align}
Since $v_n \to 1$ $\mu$-a.e., Fatou's lemma implies the following lower bound:
\begin{align}
\liminf_{n\to\infty} \int_{\mathbb{R}^d} v_n^2 h_0^2 d\mu \ge \int_{\mathbb{R}^d} h_0^2 d\mu > 0.
\end{align}
Therefore we obtain
\begin{align}
\limsup_{n\to\infty} \left( \mathcal{Q}^{\beta_c}(u_n, u_n) - \theta \int_{\mathbb{R}^d} u_n^2 d\mu \right) 
\le 0 - \theta \int_{\mathbb{R}^d} h_0^2 d\mu < 0.
\end{align}
This strictly negative quadratic form implies
that the spectral bound is strictly positive, namely $C(\theta) > 0$. 
\end{proof}

Applying the precise resolvent expansion established by
Wada \cite{Wada2022Asymptotic},
we obtain the following fractional asymptotic behavior
of the spectral function emerging from the critical point.

\begin{proposition}[{\cite[Theorem 1]{Wada2022Asymptotic}}]
  \label{prop:asymp}
  Let $\mu$ and $\nu$ be as in Theorem \ref{thm:main}. 
  Assume that $\alpha < d < 2\alpha$. As $\theta \downarrow 0$, the spectral function $C(\theta)$ obeys the fractional power scaling law
\begin{align}
C(\theta) = K \theta^p (1 + o(1)),
\end{align}
where the exponent is given by $p = \frac{\alpha}{d-\alpha} > 1$, and the prefactor $K > 0$ is explicitly determined by
\begin{align}
  \label{eq:const}
  K = \left( \frac{\alpha \, \Gamma\left(\frac{d}{2}\right)
  \left| \sin\left(\frac{d}{\alpha}\pi\right) \right|
  \langle h_0, h_0 \rangle_\mu}
  {2^{1-d} \, \pi^{1 - \frac{d}{2}} \, \beta_c^{2}
  \langle \nu, h_0 \rangle^2} \right)^{\frac{\alpha}{d-\alpha}}.
\end{align}
Here, $h_0$ denotes the critical ground state for $\beta_c \nu$,
$\langle \nu, h_0 \rangle = \int_{\mathbb{R}^d} h_0(x) \, \nu(dx)$ and
$\langle h_0, h_0 \rangle_\mu = \int_{\mathbb{R}^d} h_0(x)^2 \, \mu(dx)$.
\end{proposition}

\section{Asymptotic behavior of the Partition Function}
At $\beta = \beta_{c}$, the Feynman--Kac functional is no longer 
gaugeable, i.e., $\mathbb{E}_{x}[e^{\beta_{c} A_{\infty}^{\nu}}] = \infty$
for every $x \in \mathbb{R}^{d}$.
Hence $Z_{t}(\beta_{c}, x) \uparrow \infty$ as $t \to \infty$ for every $x$,
although $\sup_{x} Z_{t}(\beta_{c},x) < \infty$ for each fixed $t \ge 0$
by the Khasminskii lemma.
We show that it grows at most linearly, which is negligible on
every moderate deviation scale with $\log{t} \ll v_{t}$.
The key estimate is the following bound, uniformly in $x$.
In the sequel, we put $V_{\theta} := \beta_{c} \nu + \theta \mu$. 
Throughout this section we use the following notation.
For $t > 0$, put
\begin{align}
\label{eq:47}
  c_{t} := \sup_{y \in \mathbb{R}^{d}} \mathbb{E}_{y} \left[ e^{2A_{t}^{V_{1}}} \right], \quad
  q_{t} := \sup_{x,y \in \mathbb{R}^{d}} p(t,x,y) = t^{-d/\alpha}p(1,0,0).
\end{align}
Here $c_{t} < \infty$ by Khasminskii's lemma, since $2V_{1}$ is also in the Kato class,
and the formula for $q_{t}$ follows from the scaling property.
By \eqref{eq:GT}, applied to $\nu$ and $\mu$, we can fix $r > 0$ such that
\begin{align}
\label{eq:48}
  \sup_{x \in \mathbb{R}^{d}} \int_{\{|y| > r\}}^{ } G(x,y) V_{1}(dy) < \frac{1}{2}.
\end{align}

Put $\tau := \inf\{s \ge 0 : X_{s} \in \ov{B}(r)\}$
and $\eta := \mathbb{P}_{0}(|X_{1}| < r)$.
Here $\eta > 0$ because $X_{1}$ has a strictly positive density
under $\mathbb{P}_{0}$. Since $\overline{B}(r)$ is closed and the paths are
right-continuous, $X_{\tau} \in \overline{B}(r)$ on $\{\tau < \infty\}$. 

\begin{lemma}
  \label{lem:4-2}
  For all $\theta \in [0,1],\ x,z \in \mathbb{R}^{d}$ and $s \ge 0$,
  \begin{align}
  \label{eq:40}
    p^{V_{\theta}}(s+1,z,x) \le c_{1} q_{1/2} e^{sC(\theta)} \quad \text{and} \quad
    P_{1}^{V_{\theta}} 1(x) \le c_{1}^{1/2}.
  \end{align}
\end{lemma}
\begin{proof}
  Put $V := V_{\theta}$ and 
  note that $A^{V} \le A^{V_{1}},\ \mathbb{P}_{y}$-a.s.
  for every $y \in \mathbb{R}^{d}$. Hence the Schwarz inequality gives
  \begin{align}
  \label{eq:42}
    P_{1}^{V} 1(x) \le \mathbb{E}_{x} \left[ e^{2A_{1}^{V}} \right]^{1/2} \le c_{1}^{1/2}.
  \end{align}
  In the same way, for $f \in L^{2}(\mathbb{R}^{d})$ and $z \in \mathbb{R}^{d}$,
  \begin{align}
  \label{eq:46}
    |P_{1/2}^{V} f(z)|
    &\le \mathbb{E}_{z} \left[ e^{2A_{1/2}^{V}} \right]^{1/2}
      \left( \int_{\mathbb{R}^{d}}^{ } p(1/2,z,w) f(w)^{2} dw\right)^{1/2} \\
    &\le (c_{1} q_{1/2})^{1/2} \|f\|_{2}.
  \end{align}
  As the left-hand side is $|\langle p^{V}(1/2,z,\cdot) , f \rangle|$,
  we get $\|p^{V}(1/2,z,\cdot)\|_{2} \le (c_{1} q_{1/2})^{1/2}$
for every $z \in \mathbb{R}^{d}$ by duality,
and the same bound for $p^{V}(1/2,\cdot,x)$ by symmetry.
Finally, the Chapman--Kolmogorov equation and
$\|P_{s}^{V_{\theta}}\|_{2 \to 2} = e^{s C(\theta)}$ yield
\begin{align}
\label{eq:49}
  p^{V}(s+1,z,x)
  &= \int_{\mathbb{R}^{d}}^{ } p^{V}(1/2,z,w)
    \left(\int_{\mathbb{R}^{d}}^{ } p^{V}(s,w,y) p^{V}(1/2,y,x)dy \right)  dw \\
  &= \langle p^{V}(1/2,z,\cdot), P_{s}^{V} p^{V}(1/2,\cdot,x) \rangle \\
  &\le \|p^{V}(1/2, z, \cdot)\|_{2}\, \|P_{s}^{V}\|_{2 \to 2}\, \|p^{V}(1/2,\cdot,x)\|_{2} \\
  &\le c_{1} q_{1/2} e^{s C(\theta)}. 
\end{align}
\end{proof}

\begin{lemma}
  \label{lem:4-3}
  For $\theta \in [0,1]$, let $V_{\text{out}} := 1_{\ov{B}(r)^{c}} V_{\theta}$.
  Then
  \begin{align}
  \label{eq:52}
    \sup_{z \in \mathbb{R}^{d}} \mathbb{E}_{z} \left[ e^{A_{\infty}^{V_{\text{out}}}} \right]
    \le 2,
  \end{align}
  and, for every $t \ge 0$,
  \begin{align}
  \label{eq:53}
    \int_{\mathbb{R}^{d}}^{ } \mathbb{E}_{y} \left[ e^{A_{\tau}^{V_{\text{out}}}}; \tau < t \right] dy
    \le \frac{2(t+1)|B(2r)|}{\eta}, 
  \end{align}
  where $|A|$ means the volume of $A$. 
\end{lemma}
\begin{proof}
  By \eqref{eq:48}, $\mathbb{E}_{z}[A_{\infty}^{V_{\text{out}}}]
  = \int_{}^{ } G(z,y) V_{\text{out}}(dy) < \frac{1}{2}$ for every $z \in \mathbb{R}^{d}$,
  so \eqref{eq:52} follows from Khasminskii's lemma.
  In particular, $P_{s}^{V_{\text{out}}} 1 \le 2$ for all $s \ge 0$.

  If $z \in \ov{B}(r)$, the ball of radius $r$ around $z$ is contained in $B(2r)$.
  By the translation invariance and scaling, we know
  \begin{align}
  \label{eq:54}
    \mathbb{P}_{z}(X_{s} \in B(2r)) \ge \mathbb{P}_{0}(|X_{1}| < rs^{-1/\alpha}) \ge \eta
  \end{align}
  for $0 < s \le 1$, and so $\mathbb{E}_{z} \left[ \int_{0}^{1 } 1_{B(2r)}(X_{s}) ds \right]
  \ge \eta$. Since $X_{\tau} \in \ov{B}(r)$ on $\{\tau < t\}$, the strong Markov property
  at $\tau$ and the monotonicity of $A^{V_{\text{out}}}$ give
  \begin{align}
  \label{eq:55}
    \eta \mathbb{E}_{y} \left[ e^{A_{\tau}^{V_{\text{out}}}}; \tau < t \right]
    \le \mathbb{E}_{y} \left[ \int_{\tau}^{ \tau+1} e^{A_{s}^{V_{\text{out}}}}
    1_{B(2r)}(X_{s}) ds ; \tau < t\right]
    \le \int_0^{ t+1} P_{s}^{V_{\text{out}}} 1_{B(2r)}(y) ds.
  \end{align}
  Integrating in $y$ and using symmetry,
  the right-hand side becomes
  \begin{align}
  \label{eq:56}
    \int_0^{ t+1} \int_{B(2r)}^{ } P_{s}^{V_{\text{out}}} 1(y) dyds
    \le 2(t+1) |B(2r)|.
  \end{align}
  Dividing by $\eta$, we obtain \eqref{eq:53}. 
\end{proof}

\begin{lemma}
  \label{lem:growth}
  There exists a constant $M_{1} > 0$ such that for all $x \in \mathbb{R}^{d}$,
  $\theta \in [0,1]$ and $t \ge 0$,
  \begin{align}
  \label{eq:38}
    \mathbb{E}_{x} \left[ \exp{(\beta_{c} A_{t}^{\nu} + \theta A_{t}^{\mu})} \right]
    \le M_{1} (1 + t) e^{t C(\theta)}.
  \end{align}
\end{lemma}
\begin{proof}
  Fix $\theta \in [0,1]$ and $x \in \mathbb{R}^{d}$, write
  $V := V_{\theta}$ and $V_{\text{out}} = 1_{\ov{B}(r)^{c}}V$, and put $g := p^{V}(1,\cdot,x)$.
  By Lemma \ref{lem:4-2},
  \begin{align}
  \label{eq:57}
    \|g\|_{1} = P_{1}^{V} 1(x) \le c_{1}^{1/2},
  \end{align}
  and
  \begin{align}
  \label{eq:58}
  P_{s}^{V} g = p^{V}(s+1,\cdot,x) \le c_{1} q_{1/2} e^{sC(\theta)}.
  \end{align}
  Since $A^{V}$ is non-decreasing, the Chapman--Kolmogorov equation and
  symmetry give
  \begin{align}
  \label{eq:59}
    \mathbb{E}_{x} \left[ e^{A_{t}^{V}} \right]
    &\le \mathbb{E}_{x} \left[ e^{A_{t+1}^{V}} \right]
      = \int_{\ov{B}(r)}^{ } P_{t}^{V} g(y) dy + \int_{\ov{B}(r)^{c}}^{ } P_{t}^{V}g(y) dy
  \end{align}
  and the first integral is at most $c_{1}q_{1/2} |\ov{B}(r)|e^{tC(\theta)}$.
  Let $y \not\in \ov{B}(r)$. The additive functional of $1_{\ov{B}(r)} V$ does not
  increase before $\tau$, so $A^{V} = A^{V_{\text{out}}}$ on $[0,\tau]$, and
  \begin{align}
  \label{eq:62}
    P_{t}^{V}g(y) \le P_{t}^{V_{\text{out}}} g(y)
    + \mathbb{E}_{y}[e^{A_{t}^{V}} g(X_{t});\tau < t]
  \end{align}
  Also $A_{t}^{V} = A_{\tau}^{V} + A_{t-\tau}^{V}(\theta_{\tau})$ on $\{\tau < t\}$.
  By the strong Markov property,
  \begin{align}
  \label{eq:44}
    \mathbb{E}_{y}[e^{A_{t}^{V}} g(X_{t});\tau < t]
    &= \mathbb{E}_{y} \left[ e^{A_{\tau}^{V} + A_{t-\tau}^{V}(\theta_{\tau})} g(X_{t-\tau}(\theta_{\tau}));
      \tau < t\right] \\
    &= \mathbb{E}_{y} \left[ e^{A_{\tau}^{V}} \mathbb{E}_{y} \left[
      e^{A_{t-\tau}^{V}(\theta_{\tau})}g(X_{t-\tau}(\theta_{\tau})) \mid \mathcal{F}_{\tau}\right]; \tau < t \right] \\
    &= \mathbb{E}_{y} \left[ e^{A_{\tau}^{V}}
      \mathbb{E}_{X_{\tau}} \left[ e^{A_{t-\tau}^{V}}g(X_{t-\tau}) \right] ; \tau < t\right]. 
  \end{align}
  On $\{\tau < t\}$, using $g = p^{V}(1, \cdot, x)$, the Chapman--Kolmogorov
  equation, \eqref{eq:58}, and $C(\theta) \ge 0$, we see
  \begin{align}
  \label{eq:45}
    \mathbb{E}_{X_{\tau}} \left[ e^{A_{t-\tau}^{V}} g(X_{t-\tau}) \right]
    &= P_{t-\tau}^{V} g(X_{\tau})
     = \int_{\mathbb{R}^{d}} p^{V}(t-\tau, X_{\tau}, z) g(z) dz \\
    &= p^{V}(t-\tau+1, X_{\tau}, x)
     \le c_{1} q_{1/2} e^{(t - \tau)C(\theta)}
     \le c_{1} q_{1/2} e^{t C(\theta)}.
  \end{align}
  Hence we get
  \begin{align}
  \label{eq:60}
    P_{t}^{V}g(y) \le P_{t}^{V_{\text{out}}} g(y) + c_{1} q_{1/2} e^{tC(\theta)}
    \mathbb{E}_{y}\left[ e^{A_{\tau}^{V_{\text{out}}}}; \tau < t \right].
  \end{align}
  By symmetry, \eqref{eq:52} and \eqref{eq:57},
  \begin{align}
  \label{eq:61}
    \int_{\mathbb{R}^{d}}^{ } P_{t}^{V_{\text{out}}} g(y)dy
    &= \int_{\mathbb{R}^{d}}^{ } g(y) P_{t}^{V_{\text{out}}}1(y) dy \le 2c_{1}^{1/2}.
  \end{align}
  Combining this with \eqref{eq:53} and \eqref{eq:59},
  \begin{align}
  \label{eq:63}
    \mathbb{E}_{x} \left[ e^{A_{t}^{V}} \right] \le c_{1} q_{1/2} |\ov{B}(r)| e^{tC(\theta)}
    + 2c_{1}^{1/2} + \frac{2c_{1} q_{1/2} |B(2r)|}{\eta} (t + 1) e^{tC(\theta)}
    \le M_{1}(1 + t) e^{t C(\theta)},
  \end{align}
  where $M_{1}$ does not depend on $x, \theta$ and $t$.
\end{proof}

\begin{proposition}
  \label{prop:4-5}
  It holds that
  \begin{align}
  \label{eq:8}
    \lim_{t \to \infty} \frac{1}{v_{t}} \sup_{x \in \mathbb{R}^{d}} \log Z_{t}(\beta_{c},x) = 0.
  \end{align}
\end{proposition}
\begin{proof}
  Since $e^{\beta_{c} A_{t}^{\nu}} \ge 1$, we have
  $\log Z_{t}(\beta_{c},x) \ge 0$. On the other hand, Lemma
  \ref{lem:growth} with $\theta = 0$, together with $C(0) = 0$, gives
  $Z_{t}(\beta_{c},x) \le M_{1}(1+t)$ for all $x \in \mathbb{R}^{d}$
  and $t \ge 0$. Since $\log t / v_{t} \to 0$ as $t \to \infty$, we obtain
  \begin{align}
  \label{eq:15}
    0 \le \frac{1}{v_{t}} \sup_{x \in \mathbb{R}^{d}} \log Z_{t}(\beta_{c},x)
    \le \frac{\log M_{1} + \log(1+t)}{v_{t}} \to 0
    \quad (t \to \infty).
  \end{align}
\end{proof}

\section{Principal Eigenfunctions of the Supercritical Operators}

\begin{lemma}\label{lem:eigenfunction_L1}
  Assume that the Kato class measures $\mu$ and $\nu$ are
  of finite $0$-order energy integral (i.e., $\mu, \nu \in \mathcal{S}_0^{(0)}$).
  For $\theta \in (0,1)$, let $u_{\theta}$ be the strictly positive,
  $L^2$-normalized principal eigenfunction of the supercritical operator
  $\mathcal{H}^{\beta_c, \theta} = (-\Delta)^{\alpha/2} - \beta_c \nu - \theta \mu$.
  Then, $u_{\theta}$ satisfies the following properties:
  \begin{enumerate}[{\rm (i)}]
  \item $L^{1}$-integrability: $u_{\theta} \in L^{1}(\mathbb{R}^{d})$.
  \item Uniform $L^{\infty}$-boundedness:
    $\|u_{\theta}\|_{L^{\infty}(\mathbb{R}^{d})} \le M_{0} < \infty$,
    where $M_{0} := \|P_{1}^{V_{1}}\|_{2 \to \infty}$ is a constant independent of $\theta$. 
  \end{enumerate}
\end{lemma}

\begin{proof}
  \begin{enumerate}[(i)]
  \item Since $\theta > 0$, the operator is strictly supercritical,
    and its principal eigenvalue is given by $-C(\theta) < 0$.
    The eigenfunction $u_{\theta} \in \mathcal{F}$ satisfies the eigenvalue equation
    in the weak sense.
    By applying the $\gamma$-resolvent $G_{\gamma}$
    of the symmetric $\alpha$-stable process
    with parameter $\gamma = C(\theta) > 0$,
    the function $u_{\theta}$ satisfies the following integral equation: 
    \begin{align}
      \label{eq:eigen-int-eq}
      u_{\theta}(x) = \int_{\mathbb{R}^d} G_{C(\theta)}(x, y) u_{\theta}(y) V_{\theta}(dy)
      \quad \text{for a.e. } x \in \mathbb{R}^{d}.
    \end{align}
    Integrating both sides over $\mathbb{R}^d$ with respect to
    $dx$ and applying Fubini's theorem, we have
    \begin{align}
      \int_{\mathbb{R}^d} u_{\theta}(x) dx
      &= \int_{\mathbb{R}^d} \left( \int_{\mathbb{R}^d}
        G_{C(\theta)}(x, y) dx \right) u_{\theta}(y) V_{\theta}(dy) \\
      &= \int_{\mathbb{R}^{d}}^{ } \left( \int_{\mathbb{R}^{d}}^{ }\left( \int_0^{ \infty}
        e^{-C(\theta) t}p(t,x,y) dt\right)dx \right) u_{\theta}(y) V_{\theta}(dy) \\
      &= \frac{1}{C(\theta)} \int_{\mathbb{R}^d} u_{\theta}(y) V_{\theta}(dy).
        \label{eq:rel}
    \end{align}
    Here, we use the Markovian property of the symmetric $\alpha$-stable process 
    ($\int_{\mathbb{R}^d} p(t, x, y) dx = 1$),
    which directly yields $\int_{\mathbb{R}^d} G_{\gamma}(x, y) dx = 1/\gamma$. 
    Since $V_{\theta} = \beta_{c}\nu + \theta\mu \in \mathcal{S}_{0}^{(0)}$,
    the inequality \eqref{eq:4}, extended from $\mathcal{F} \cap C_{0}(\mathbb{R}^{d})$
    to $\mathcal{F}$ by approximation and applied to $u_{\theta} \in \mathcal{F}$, gives 
    \begin{align}
      \label{eq:30}
      \int_{\mathbb{R}^{d}}^{ } u_{\theta}(y) V_{\theta}(dy) < \infty. 
    \end{align}
    Combining \eqref{eq:rel} and \eqref{eq:30},
    we can conclude that $u_{\theta} \in L^{1}(\mathbb{R}^{d})$.
  \item By the eigenvalue equation
    $u_{\theta} = \exp(-C(\theta)s) P_{s}^{V_{\theta}} u_{\theta}$ for $s = 1$,
    and the monotonicity of the multiplicative functionals
    $e^{A_{t}^{V_{\theta}}} \le e^{A_{t}^{V_{1}}}$ with $V_{1} = \beta_{c} \nu + \mu$,
    the operator norm from $L^{2}(\mathbb{R}^{d})$ to $L^{\infty}(\mathbb{R}^{d})$
    is bounded from above as $\| P_{1}^{V_{\theta}} \|_{2 \to \infty}
    \le \left\| P_{1}^{V_{1}} \right\|_{2 \to \infty}$.
    Because $V_{1}$ is a Kato class measure, the Feynman--Kac semigroup
    $\{P_{s}^{V_{1}}\}$ is ultracontractive, mapping $L^{2}(\mathbb{R}^{d})$
    bounded into $L^{\infty}(\mathbb{R}^{d})$ for $s = 1$.
    Taking the $L^{\infty}$-norm of both sides of
    $u_{\theta} = \exp(-C(\theta)) P_{1}^{V_{\theta}} u_{\theta}$ with $\|u_{\theta}\|_{2} = 1$
    and $C(\theta) > 0$, we deduce
    \begin{align}
      \label{eq:31}
      \left\| u_{\theta} \right\|_{\infty}
      \le \exp(-C(\theta)) \left\| P_{1}^{V_{\theta}} \right\|_{2 \to \infty}
      \le \left\| P_{1}^{V_{1}} \right\|_{2 \to \infty} =: M_{0} < \infty.
    \end{align}
    Hence, $\{u_{\theta}\}$ is uniformly bounded by a finite constant $M_{0}$
    independent of $\theta \in (0,1)$. 
  \end{enumerate}
\end{proof}

\begin{remark}
\label{rem:canonical-rep}
  Let $\theta \in (0,1)$, $V_{1} := \beta_{c}\nu + \mu$, and write
  $A_{t}^{\theta} := A_{t}^{V_{\theta}} = \beta_{c}A_{t}^{\nu} + \theta A_{t}^{\mu}$
  and $A_{t}^{1} := A_{t}^{V_{1}}$.
  Recall that $A^{\nu}$ and $A^{\mu}$ are PCAFs in the strict sense, that is,
  they are defined and additive under $\mathbb{P}_{x}$ for every
  $x \in \mathbb{R}^{d}$, without an exceptional set. Hence all expectations
  of the form $\mathbb{E}_{x}[e^{A_{t}^{\theta}} f(X_{t})]$ are defined for
  every starting point $x \in \mathbb{R}^{d}$, and the Markov property of
  $\mathbf{M}^{\alpha}$, combined with the additivity of $A^{\theta}$,
  can be used at every $x \in \mathbb{R}^{d}$. Moreover, for $t > 0$ and
  $x \in \mathbb{R}^{d}$, the law of $X_{t}$ under $\mathbb{P}_{x}$ has
  the density $p(t, x, \cdot)$; consequently, if two Borel functions
  $f_{1}$ and $f_{2}$ agree almost everywhere, then
  $f_{1}(X_{t}) = f_{2}(X_{t})$ $\mathbb{P}_{x}$-a.s.

  Let $c_{t}$ and $q_{t}$ be as in \eqref{eq:47}. Since $A_{t}^{\theta} \le A_{t}^{1}$,
  the Schwarz inequality yields, for all $x \in \mathbb{R}^{d}$, $t > 0$ and
  $f \in L^{2}(\mathbb{R}^{d})$,
  \begin{align}
  \label{eq:22}
    \mathbb{E}_{x}\bigl[ e^{A_{t}^{\theta}} |f|(X_{t}) \bigr]
    \le \mathbb{E}_{x}\bigl[ e^{2A_{t}^{1}} \bigr]^{1/2}
        \Bigl( \int_{\mathbb{R}^{d}} p(t, x, y) f(y)^{2}\, dy \Bigr)^{1/2}
    \le (c_{t} q_{t})^{1/2} \|f\|_{2} .
  \end{align}
  Thus, for $t > 0$, the function
  $x \mapsto \mathbb{E}_{x}[e^{A_{t}^{\theta}} f(X_{t})]$ is finite everywhere.
  By the observation on the law of $X_{t}$ above, it depends only on the
  class of $f$ in $L^{2}(\mathbb{R}^{d})$, and by \eqref{eq:28} it
  represents $P_{t}^{V_{\theta}} f$.
\end{remark}

\begin{lemma}
\label{lem:version}
  Let $0 < \theta < 1$ and write
  $A_{t}^{\theta} := A_{t}^{V_{\theta}} = \beta_{c} A_{t}^{\nu} + \theta A_{t}^{\mu}$.
  Define
  \begin{align}
  \label{eq:16}
    \widetilde{u}_{\theta}(x) := e^{-C(\theta)}
    \mathbb{E}_{x} \left[ e^{A_{1}^{\theta}} u_{\theta}(X_{1}) \right],
    \quad x \in \mathbb{R}^{d}.
  \end{align}
  Then $\widetilde{u}_{\theta}$ is a version of $u_{\theta}$ 
  with the following properties: 
  \begin{enumerate}[{\rm (i)}]
    \item For all $x \in \mathbb{R}^{d}$ and $t \ge 0$,
      \begin{align}
      \label{eq:eigen-pt}
        \mathbb{E}_{x}\bigl[ e^{A_{t}^{\theta}} \widetilde{u}_{\theta}(X_{t}) \bigr]
        = e^{t C(\theta)} \widetilde{u}_{\theta}(x).
      \end{align}
    \item $0 \le \widetilde{u}_{\theta}(x) \le M_{0}$ for all $x \in \mathbb{R}^{d}$,
      where $M_{0}$ is the constant of
      Lemma \ref{lem:eigenfunction_L1}(ii).
    \item $\widetilde{u}_{\theta}$ is quasi-continuous.
    \item For all $x \in \mathbb{R}^{d}$,
      \begin{align}
      \label{eq:eigen-int-pt}
        \widetilde{u}_{\theta}(x) = \int_{\mathbb{R}^{d}} G_{C(\theta)}(x, z)\,
        \widetilde{u}_{\theta}(z)\, V_{\theta}(dz).
      \end{align}
    \end{enumerate}
    In what follows, we denote this version $\widetilde{u}_{\theta}$
    again by $u_{\theta}$. 
\end{lemma}
\begin{proof}
   Write $A_{t} := A_{t}^{\theta}$, $C := C(\theta)$ and
  $A_{t}^{1} := A_{t}^{V_{1}}$.
  Since $V_{1}$ belongs to the Kato class, Khasminskii's lemma yields
  \begin{align}
  \label{eq:Khas}
    \lim_{t \downarrow 0} \sup_{y \in \mathbb{R}^{d}}
    \mathbb{E}_{y}\bigl[ e^{A_{t}^{1}} \bigr] = 1.
  \end{align}
  By Remark \ref{rem:canonical-rep}, $\widetilde{u}_{\theta}$ is a finite Borel function
  which does not depend on the choice of the representative of $u_{\theta}$.
  Since $u_{\theta}$ is an eigenfunction of $\mathcal{H}^{\beta_{c}, \theta}$
  with eigenvalue $-C$, we have
  $P_{1}^{V_{\theta}} u_{\theta} = e^{C} u_{\theta}$ in
  $L^{2}(\mathbb{R}^{d})$, and hence $\widetilde{u}_{\theta} = u_{\theta}$ almost
  everywhere. We prove (i)--(iv) for $\widetilde{u}_{\theta}$. 
  
  \begin{enumerate}[(i)]
  \item The case $t = 0$ is trivial; let $t > 0$ and
  $x \in \mathbb{R}^{d}$. By the Markov property at time $t$ and the
  additivity of $A$,
  \begin{align}
    \mathbb{E}_{x}\bigl[ e^{A_{t}} \widetilde{u}_{\theta}(X_{t}) \bigr]
    = e^{-C}\, \mathbb{E}_{x}\bigl[ e^{A_{t+1}} u_{\theta}(X_{t+1}) \bigr],
  \end{align}
  and by the Markov property at time $1$, the right-hand side equals
  $e^{-C}\, \mathbb{E}_{x}[e^{A_{1}} g(X_{1})]$ with
  $g(y) := \mathbb{E}_{y}[e^{A_{t}} u_{\theta}(X_{t})]$. The function
  $g$ represents $P_{t}^{V_{\theta}} u_{\theta} = e^{tC} u_{\theta}$, so
  $g = e^{tC} u_{\theta}$ almost everywhere, and therefore
  $g(X_{1}) = e^{tC} u_{\theta}(X_{1})$ $\mathbb{P}_{x}$-a.s. Hence
  \begin{align}
    \mathbb{E}_{x}\bigl[ e^{A_{t}} \widetilde{u}_{\theta}(X_{t}) \bigr]
    = e^{(t-1)C}\, \mathbb{E}_{x}\bigl[ e^{A_{1}} u_{\theta}(X_{1}) \bigr]
    = e^{tC}\, \widetilde{u}_{\theta}(x),
  \end{align}
  which proves \eqref{eq:eigen-pt}.

  \item By Lemma \ref{lem:eigenfunction_L1}(ii) and the positivity of
  $u_{\theta}$, we have $0 \le u_{\theta} \le M_{0}$ almost everywhere,
  and so the function $w := (\widetilde{u}_{\theta} \vee 0) \wedge M_{0}$ coincides
  with $\widetilde{u}_{\theta}$ almost everywhere. Let $x \in \mathbb{R}^{d}$ and
  $t > 0$. Since $\widetilde{u}_{\theta}(X_{t}) = w(X_{t})$ $\mathbb{P}_{x}$-a.s.,
  (i) gives
  \begin{align}
    0 \le \widetilde{u}_{\theta}(x)
    = e^{-tC}\, \mathbb{E}_{x}\bigl[ e^{A_{t}} w(X_{t}) \bigr]
    \le M_{0} \sup_{y \in \mathbb{R}^{d}} \mathbb{E}_{y}\bigl[ e^{A_{t}^{1}} \bigr].
  \end{align}
  Letting $t \downarrow 0$ and using \eqref{eq:Khas}, we obtain
  $\widetilde{u}_{\theta}(x) \le M_{0}$.

  \item Let $u^{\ast}$ be a quasi-continuous version of
  $u_{\theta} \in \mathcal{F}$. Then $u^{\ast} = \widetilde{u}_{\theta}$ almost
  everywhere, and $0 \le u^{\ast} \le M_{0}$ quasi-everywhere. Since
  $\mathbf{M}^{\alpha}$ has a transition density, sets of zero capacity
  are polar (\cite[Theorem 4.1.2 and Theorem 4.2.1]{FOT}), and $t \mapsto u^{\ast}(X_{t})$ is right-continuous
  $\mathbb{P}_{x}$-a.s.\ for quasi-every $x$ (\cite[Theorem 4.2.2]{FOT}).
  Hence there is
  a set $N$ of zero capacity such that, for $x \notin N$,
  $\mathbb{P}_{x}$-a.s., $0 \le u^{\ast}(X_{t}) \le M_{0}$ for all
  $t \ge 0$ and $u^{\ast}(X_{t}) \to u^{\ast}(x)$ as $t \downarrow 0$. Fix
  $x \notin N$ and $t > 0$. Since $u^{\ast}(X_{t}) = \widetilde{u}_{\theta}(X_{t})$
  $\mathbb{P}_{x}$-a.s., (i) gives
  $\mathbb{E}_{x}[e^{A_{t}} u^{\ast}(X_{t})] = e^{tC} \widetilde{u}_{\theta}(x)$, while
  \begin{align}
    \Bigl| \mathbb{E}_{x}\bigl[ e^{A_{t}} u^{\ast}(X_{t}) \bigr]
      - \mathbb{E}_{x}\bigl[ u^{\ast}(X_{t}) \bigr] \Bigr|
    \le M_{0} \Bigl( \sup_{y \in \mathbb{R}^{d}}
      \mathbb{E}_{y}\bigl[ e^{A_{t}^{1}} \bigr] - 1 \Bigr).
  \end{align}
  Letting $t \downarrow 0$, by \eqref{eq:Khas} and the bounded
  convergence theorem we obtain $\widetilde{u}_{\theta}(x) = u^{\ast}(x)$. Thus
  $\widetilde{u}_{\theta} = u^{\ast}$ quasi-everywhere, and $\widetilde{u}_{\theta}$ is
  quasi-continuous.

  \item Fix $x \in \mathbb{R}^{d}$ and $t > 0$. Since $A$ is continuous,
  $e^{A_{t}} = 1 + \int_{0}^{t} e^{A_{t} - A_{s}}\, dA_{s}$. We multiply
  this by $e^{-tC} \widetilde{u}_{\theta}(X_{t}) \ge 0$ and take expectations. The
  left-hand side becomes $\widetilde{u}_{\theta}(x)$ by (i). For the integral, the
  Markov property at time $s$ and (i) give
  $\mathbb{E}_{x}[\,e^{A_{t} - A_{s}} \widetilde{u}_{\theta}(X_{t}) \mid \mathcal{F}_{s}]
  = e^{(t-s)C} \widetilde{u}_{\theta}(X_{s})$, and therefore
  \begin{align}
    \widetilde{u}_{\theta}(x)
    = e^{-tC}\, \mathbb{E}_{x}\bigl[ \widetilde{u}_{\theta}(X_{t}) \bigr]
      + \mathbb{E}_{x}\Bigl[ \int_{0}^{t} e^{-Cs}\, \widetilde{u}_{\theta}(X_{s})\, dA_{s} \Bigr].
  \end{align}
  By (ii), the first term is at most $M_{0} e^{-Ct}$, which tends to $0$
  as $t \to \infty$. By monotone convergence, the second term increases
  to $\mathbb{E}_{x}[\int_{0}^{\infty} e^{-Cs} \widetilde{u}_{\theta}(X_{s})\, dA_{s}]$,
  which we denote by $\psi(x)$. Thus $\widetilde{u}_{\theta} = \psi$ everywhere, and it
  remains to show that $\psi(x) = h(x)$ for every $x$, where $h(x)$ denotes
  the right-hand side of \eqref{eq:eigen-int-pt}. In the proof of (iii) we
  saw that $\widetilde{u}_{\theta}$ coincides quasi-everywhere with the quasi-continuous
  version of $u_{\theta}$; since $V_{\theta}$ charges no set of zero
  capacity, \eqref{eq:eigen-int-eq} yields $h = \widetilde{u}_{\theta} = \psi$ almost
  everywhere. Note also that $\psi \le M_{0}$ and
  $h \le M_{0} \sup_{x} \int_{\mathbb{R}^{d}} G(x,y)\, V_{\theta}(dy) < \infty$.
  Now let $s > 0$. By the Markov property at
  time $s$ and by the Chapman--Kolmogorov equation, respectively,
  \begin{align}
    \psi(x) &= \mathbb{E}_{x}\Bigl[ \int_{0}^{s} e^{-tC}\, \widetilde{u}_{\theta}(X_{t})\,
      dA_{t} \Bigr] + e^{-sC} \int_{\mathbb{R}^{d}} p(s,x,z)\, \psi(z)\, dz, \\
    h(x) &= \int_{0}^{s} e^{-tC} \int_{\mathbb{R}^{d}} p(t,x,y)\,
      \widetilde{u}_{\theta}(y)\, V_{\theta}(dy)\, dt
      + e^{-sC} \int_{\mathbb{R}^{d}} p(s,x,z)\, h(z)\, dz .
  \end{align}
  The last terms coincide because $\psi = h$ almost everywhere. Since
  $0 \le \widetilde{u}_{\theta} \le M_{0}$, $A \le A^{1}$ and $V_{\theta} \le V_{1}$, we get
  \begin{align}
    |\psi(x) - h(x)|
    \le M_{0} \Bigl( \sup_{y} \mathbb{E}_{y}\bigl[ e^{A_{s}^{1}} \bigr] - 1
      + \sup_{y} \int_{0}^{s} \int_{\mathbb{R}^{d}} p(t,y,z)\, V_{1}(dz)\, dt
    \Bigr),
  \end{align}
  which tends to $0$ as $s \downarrow 0$ by \eqref{eq:Khas} and since $V_{1}$
  belongs to the Kato class. Hence $\psi(x) = h(x)$ for every $x$.
\end{enumerate}
\end{proof}

\begin{lemma}
  \label{lem:lower-bdd}
  There exist $\theta_{0} \in (0,1)$ and a strictly positive function
  $\rho$ on $\mathbb{R}^{d}$ such that 
  \begin{align}
  \label{eq:17}
  u_{\theta}(x) \ge \rho(x) C(\theta)
  \end{align}
  for all $x \in \mathbb{R}^{d}$ and $0 < \theta \le \theta_{0}$. 
\end{lemma}
\begin{proof}
  Since $V_{1} = \beta_{c} \nu + \mu$ is Green-tight, we can choose an $R_{0} > 0$
  such that for $\theta \in (0,1)$, 
  \begin{align}
    \label{eq:half}
    \sup_{z \in \mathbb{R}^{d}} \int_{\{|y| > R_{0}\}}^{ } G(y,z) V_{\theta}(dy)
    \le \sup_{z \in \mathbb{R}^{d}} \int_{\{|y| > R_{0}\}}^{ } G(y,z) V_{1}(dy)
    \le \frac{1}{2}.
  \end{align}
  Note that $R_{0}$ does not depend on $\theta$. 
  Since $C(\theta)$ is a finite convex function with $C(0) = 0$, it is continuous,
  and we can take $\theta_{0} \in (0,1)$ such that
  $C(\theta) \le 1$ for $0 < \theta \le \theta_{0}$.
  Put
  \begin{align}
  \label{eq:23}
    \rho(x) := \frac{1}{2M_{0}} \inf_{|y| \le R_{0}} G_{1}(x,y), \quad x \in \mathbb{R}^{d},
  \end{align}
  which is strictly positive because $p(s,x,y)$ is continuous
  and strictly positive. Note also that $\rho(x)$ is independent of $\theta$. 
  Since $C(\theta) \le 1$, we have $G_{C(\theta)}(x,y) \ge G_{1}(x,y)$.
  Hence by \eqref{eq:eigen-int-pt},
  \begin{align}
  \label{eq:24}
    u_{\theta}(x)
    &\ge \int_{\{|y| \le R_{0}\}}^{ } G_{1}(x,y) u_{\theta}(y) V_{\theta}(dy)
      \ge 2M_{0} \rho(x) \int_{\{|y| \le R_{0}\}}^{ } u_{\theta}(y) V_{\theta}(dy).
  \end{align}
  Changing $x \to y$ in \eqref{eq:eigen-int-pt},
  and integrating both sides over $\{|y| > R_{0}\}$ with respect to $V_{\theta}(dy)$ and
  applying Fubini's theorem, we have
  \begin{align}
  \label{eq:18}
    \int_{\{|y| > R_{0}\}}^{ } u_{\theta}(y) V_{\theta}(dy)
    &= \int_{\mathbb{R}^{d}}^{ } u_{\theta}(z) \left( \int_{\{|y| > R_{0}\}}^{ }
      G_{C(\theta)}(y,z) V_{\theta}(dy)\right) V_{\theta}(dz) 
    \le \frac{1}{2} \int_{\mathbb{R}^{d}}^{ } u_{\theta}(z) V_{\theta}(dz),
  \end{align}
  where the last inequality follows from $G_{C(\theta)}(x,y) \le G(x,y)$ and
  \eqref{eq:half}. By \eqref{eq:rel}  and \eqref{eq:30} in the proof of
  Lemma \ref{lem:eigenfunction_L1}(i),
  \begin{align}
  \label{eq:33}
    \int_{\mathbb{R}^{d}}^{ } u_{\theta}(y) V_{\theta}(dy)
    = C(\theta) \int_{\mathbb{R}^{d}}^{ } u_{\theta}(y)\, dy < \infty.
  \end{align}
  Since this total mass is finite, we may subtract \eqref{eq:18} from it,
  and obtain
  \begin{align}
  \label{eq:lem-5-3-1}
    \int_{\{|y| \le R_{0}\}}^{ } u_{\theta}(y) V_{\theta}(dy) \ge \frac{1}{2} \int_{\mathbb{R}^{d}}^{ }
    u_{\theta}(y) V_{\theta}(dy).
  \end{align}
  Since $u_{\theta}$ is the $L^{2}$-normalized eigenfunction, it holds that
  \begin{align}
  \label{eq:26}
    1 = \int_{\mathbb{R}^{d}} u_{\theta}(x)^{2} dx
    \le  M_{0} \int_{\mathbb{R}^{d}}^{ } u_{\theta}(x) dx.
  \end{align}
  Combining \eqref{eq:24}, \eqref{eq:lem-5-3-1}, \eqref{eq:rel} and
  \eqref{eq:26},  we obtain
  \begin{align}
  \label{eq:25}
    u_{\theta}(x) &\ge 2M_{0} \rho(x) \int_{\{|y| \le R_{0}\}}^{ } u_{\theta}(y) V_{\theta}(dy)
                    \ge M_{0} \rho(x) \int_{\mathbb{R}^{d}}^{ } u_{\theta}(y) V_{\theta}(dy) \\
                  &= \rho(x) C(\theta) M_{0} \int_{\mathbb{R}^{d}}^{ } u_{\theta}(y) dy
                    \ge \rho(x) C(\theta).
  \end{align}
  The proof is completed. 
\end{proof}

\begin{lemma}
  \label{lem:lower-bdd-2}
  For all $0 < \theta \le \theta_{0},\ x \in \mathbb{R}^{d}$ and $t \ge 0$,
  \begin{align}
  \label{eq:9}
    \mathbb{E}_{x} \left[ \exp \left( \beta_{c} A_{t}^{\nu} + \theta A_{t}^{\mu} \right) \right]
    \ge \frac{\rho(x) C(\theta)}{M_{0}} e^{t C(\theta)}.
  \end{align}
\end{lemma}
\begin{proof}
Note that the left-hand side of \eqref{eq:9} equals $P_{t}^{V_{\theta}}1(x)$.
Since $0\le u_\theta\le M_0$ everywhere by
Lemma \ref{lem:version}(ii), and since $P^{V_\theta}_t$ is positivity
preserving, we have $P_{t}^{V_{\theta}}1(x)\ge M_0^{-1}P_{t}^{V_{\theta}}u_\theta(x)$.
Using Lemma \ref{lem:version}(i) and then Lemma \ref{lem:lower-bdd}, we obtain
\begin{align}
\label{eq:19}
  P_{t}^{V_{\theta}}1(x) &\ge \frac{1}{M_{0}} P_{t}^{V_{\theta}} u_{\theta}(x)
                           = \frac{e^{tC(\theta)}}{M_{0}} u_{\theta}(x)
                           \ge \frac{\rho(x) C(\theta)}{M_{0}} e^{t C(\theta)}
                           \quad \text{for any $x \in \mathbb{R}^{d}$}.
\end{align}
\end{proof}

\section{Proof of the main theorem and an example}
Throughout this section we fix $x \in \mathbb{R}^d$ and the scaling
function $b_t$ of Theorem \ref{thm:main}, and we let $K > 0$ and
$p = \alpha/(d-\alpha) > 1$ be the constants of
Proposition \ref{prop:asymp}. For $\theta \in \mathbb{R}$ we set
$\theta_t := \theta v_t / b_t$ and
\begin{align}
\label{eq:Lambda_t}
  \Lambda_t(\theta)
  := \frac{1}{v_t} \log \mathbb{E}^{\beta_c \nu}_{x,t}
     \left[ \exp\left( \theta \frac{v_t}{b_t} A^\mu_t \right) \right]
  = \frac{1}{v_t} \log \mathbb{E}_x
     \left[ \exp\left( \beta_c A^\nu_t + \theta_t A^\mu_t \right) \right]
    - \frac{1}{v_t} \log Z_t(\beta_c, x),
\end{align}
which takes values in $(-\infty, \infty]$. We also define
\begin{align}
\label{eq:Lambda}
  \Lambda(\theta) :=
  \begin{cases}
    K \theta^p & (\theta > 0), \\
    0 & (\theta \le 0).
  \end{cases}
\end{align}
Theorem \ref{thm:main} will be derived from the G\"artner--Ellis
theorem. The main step is Proposition \ref{prop:scgf}, which shows
that $\Lambda_t \to \Lambda$ pointwise on $\mathbb{R}$.

First, $v_t \to \infty$ by the assumption $v_t / \log t \to \infty$,
and since $b_t / t \to 0$,
\begin{align}
\label{eq:vb}
  \frac{v_t}{b_t} = \left( \frac{b_t}{t} \right)^{\frac{d-\alpha}{2\alpha-d}}
  \longrightarrow 0 \quad (t \to \infty).
\end{align}
Second, $p - 1 = (2\alpha - d)/(d - \alpha)$ gives $v_t^{p-1} = b_t^p / t$,
so that
\begin{align}
\label{eq:scale-id}
  \frac{t}{v_t}\, \theta_t^p = \theta^p
  \qquad (\theta > 0,\ t > 0).
\end{align}

\begin{lemma}
\label{lem:theta-pos}
  For every $\theta > 0$,
  \begin{align}
    \lim_{t \to \infty} \frac{1}{v_t} \log \mathbb{E}_x
    \left[ \exp\left( \beta_c A^\nu_t + \theta_t A^\mu_t \right) \right]
    = K \theta^p.
  \end{align}
\end{lemma}
\begin{proof}
  By \eqref{eq:vb} and $v_{t} \to \infty$, there is $t_0 \ge 1$ such that
  $0 < \theta_t < \theta_{0}$ and $v_t \ge 1$ for all $t \ge t_0$.
  Since $\theta_{0} < 1$, we may apply Lemma \ref{lem:growth} and
  Lemma \ref{lem:lower-bdd-2} with $\theta_t$ in place of $\theta$;
  for $t \ge t_0$ this gives
  \begin{align}
  \label{eq:two-sided}
    t C(\theta_t) + \log \frac{\rho(x) C(\theta_t)}{M_0}
    \le \log \mathbb{E}_x
       \left[ \exp\left( \beta_c A^\nu_t + \theta_t A^\mu_t \right) \right]
    \le t C(\theta_t) + \log M_1 + \log(1 + t).
  \end{align}
  As $\theta_t \to 0$, Proposition \ref{prop:asymp} and
  \eqref{eq:scale-id} imply
  \begin{align}
  \label{eq:main-term}
    \frac{t}{v_t}\, C(\theta_t)
    = \frac{t}{v_t}\, K \theta_t^p \bigl(1 + o(1)\bigr)
    = K \theta^p \bigl(1 + o(1)\bigr).
  \end{align}
  It remains to see that the other terms in \eqref{eq:two-sided} are
  negligible compared with $v_t$. On the right-hand side this is clear
  from $v_t / \log t \to \infty$. On the left-hand side,
  Proposition \ref{prop:asymp} yields $t_1 \ge t_0$ such that
  $C(\theta_t) \ge K \theta_t^p / 2$ for $t \ge t_1$, and
  \eqref{eq:scale-id} together with $v_t \ge 1$ gives
  $\theta_t^p = \theta^p v_t / t \ge \theta^p / t$. Consequently,
  \begin{align}
    \log \frac{\rho(x) C(\theta_t)}{M_0}
    \ge \log \frac{\rho(x) K \theta^p}{2 M_0} - \log t
    \qquad (t \ge t_1),
  \end{align}
  where the first term on the right is finite since $\rho(x) > 0$.
  Dividing \eqref{eq:two-sided} by $v_t$ and letting $t \to \infty$, we
  obtain the assertion from \eqref{eq:main-term}.
\end{proof}

The next lemma is an elementary fact on convex functions; it allows us
to pass from positive to negative values of $\theta$.

\begin{lemma}
\label{lem:convex}
  Let $\{\psi_t\}_{t > 0}$ be a family of convex functions on
  $\mathbb{R}$ with values in $(-\infty, \infty]$ such that
  $\psi_t(0) = 0$ and $\psi_t(\theta) \le 0$ for all $\theta < 0$ and
  $t > 0$. Assume that there are $K > 0$ and $p > 1$ with
  $\lim_{t \to \infty} \psi_t(\theta) = K \theta^p$ for every
  $\theta > 0$. Then $\lim_{t \to \infty} \psi_t(\theta) = 0$ for every
  $\theta < 0$.
\end{lemma}
\begin{proof}
  Fix $\theta < 0$ and $\theta' > 0$. For all sufficiently large $t$,
  $\psi_t(\theta')$ is finite. Writing $0$ as the convex combination
  $0 = \lambda \theta + (1 - \lambda) \theta'$ with
  $\lambda = \theta' / (\theta' - \theta) \in (0, 1)$, we get from
  convexity and $\psi_t(0) = 0$ that
  \begin{align}
    0 \le \lambda \psi_t(\theta) + (1 - \lambda) \psi_t(\theta'),
    \quad\text{that is,}\quad
    \psi_t(\theta) \ge \frac{\theta}{\theta'}\, \psi_t(\theta').
  \end{align}
  Letting $t \to \infty$ gives
  $\liminf_{t \to \infty} \psi_t(\theta) \ge -|\theta| K \theta'^{\,p-1}$.
  Because $p > 1$, the right-hand side tends to $0$ as
  $\theta' \downarrow 0$, so $\liminf_{t \to \infty} \psi_t(\theta) \ge 0$.
  Combined with $\psi_t(\theta) \le 0$, this proves the lemma.
\end{proof}

\begin{proposition}
\label{prop:scgf}
  For every $\theta \in \mathbb{R}$,
  $\lim_{t \to \infty} \Lambda_t(\theta) = \Lambda(\theta)$.
\end{proposition}
\begin{proof}
  Since $Z_t(\beta_c, x) \ge 1$, Proposition \ref{prop:4-5} gives
  \begin{align}
  \label{eq:Z-vanish}
    0 \le \frac{1}{v_t} \log Z_t(\beta_c, x)
    \le \frac{1}{v_t} \sup_{y \in \mathbb{R}^d} \log Z_t(\beta_c, y)
    \longrightarrow 0 \quad (t \to \infty).
  \end{align}
  For $\theta > 0$ the assertion therefore follows from
  Lemma \ref{lem:theta-pos}. For $\theta \le 0$ we apply
  Lemma \ref{lem:convex} to $\psi_t := \Lambda_t$. Each $\Lambda_t$ is
  convex, since it is obtained from the logarithmic moment generating
  function of $A^\mu_t$ under $\mathbb{P}^{\beta_c \nu}_{x,t}$ by a
  linear change of the variable and multiplication by $1/v_t > 0$.
  Clearly $\Lambda_t(0) = 0$, and $\Lambda_t(\theta) \le 0$ for
  $\theta < 0$ because $A^\mu_t \ge 0$.
  The remaining assumption of Lemma \ref{lem:convex},
  namely $\lim_{t \to \infty} \Lambda_t(\theta) = K \theta^p$ for $\theta > 0$,
  has already been proved. 
  Hence $\Lambda_t(\theta) \to 0 = \Lambda(\theta)$ for $\theta < 0$,
  and the case $\theta = 0$ is trivial.
\end{proof}

\begin{proof}[Proof of Theorem \ref{thm:main}]
  By Proposition \ref{prop:scgf}, the scaled cumulant generating
  functions $\Lambda_t$ of $A^\mu_t / b_t$ under
  $\mathbb{P}^{\beta_c \nu}_{x,t}$, with speed $v_t \to \infty$,
  converge pointwise to the function $\Lambda$ in \eqref{eq:Lambda}.
  This limit is finite on $\mathbb{R}$, and it is differentiable:
  its derivative is $p K \theta^{p-1}$ on $(0, \infty)$ and $0$ on
  $(-\infty, 0)$, and both one-sided derivatives at $0$ vanish because
  $p > 1$. In particular, $\Lambda$ is lower semicontinuous and
  essentially smooth. The G\"artner--Ellis theorem
  \cite[Theorem 2.3.6]{DemboZeitouni} therefore shows that the laws
  of $A^\mu_t / b_t$ under $\mathbb{P}^{\beta_c \nu}_{x,t}$ satisfy
  the large deviation principle with speed $v_t$ and the good rate
  function
  \begin{align}
    \Lambda^{\ast}(y)
    := \sup_{\theta \in \mathbb{R}} \{ \theta y - \Lambda(\theta) \}
    \qquad (y \in \mathbb{R}).
  \end{align}

  It remains to identify $\Lambda^{\ast}$ with $I$. For $y < 0$, letting
  $\theta \to -\infty$ in $\theta y - \Lambda(\theta) = \theta y$
  gives $\Lambda^{\ast}(y) = \infty$. For $y \ge 0$, every $\theta \le 0$
  gives $\theta y - \Lambda(\theta) \le 0$, while on $(0, \infty)$ the
  concave function $\theta \mapsto \theta y - K \theta^p$ attains its
  maximum at $\theta_{\ast} = (y / (pK))^{1/(p-1)}$. Since
  $\Lambda(\theta_{\ast}) = K \theta_{\ast}^p = y \theta_{\ast} / p$, we obtain
  \begin{align}
  \label{eq:rate-const}
    \Lambda^{\ast}(y) = \Bigl( 1 - \frac{1}{p} \Bigr) \theta_{\ast} y
    = c_{\ast}\, y^{\frac{p}{p-1}},
    \qquad
    c_{\ast} := (p - 1)\, p^{-\frac{p}{p-1}}\, K^{-\frac{1}{p-1}},
  \end{align}
  and this is also valid for $y = 0$. As $p = \alpha/(d-\alpha)$,
  we have $p / (p-1) = \alpha / (2\alpha - d)$,
  so $\Lambda^{\ast}$ coincides with $I$, which completes the proof.
\end{proof}

We point out that the proof above relies only on the two-sided bounds
of Lemmas \ref{lem:growth} and \ref{lem:lower-bdd-2}; no asymptotic
expansion of the Feynman--Kac semigroup is needed.

\begin{remark}
  \label{rem:scale}
  Unlike the standard moderate deviation principle (MDP) 
  established for general ergodic Markov processes (see, e.g., \cite{Gao2017Long}), 
  where the growth order of the scaling function $b_t$ is strictly restricted 
  to the range between $t^{1/2}$ (the central limit theorem scale) 
  and $t^1$ (the large deviation principle scale), 
  the order of our scaling function $b_t$ can drop below $1/2$.  

  In our fractional MDP, the lower bound of the growth order of $b_t$ 
  is inherently determined by the dimension $d$
  and the stability index $\alpha$ as $(d-\alpha)/\alpha$. 
  Therefore, the order of $b_t$ can be smaller than $1/2$ if $d < 1.5\alpha$, 
  and must be larger than $1/2$ if $d > 1.5\alpha$.

  This phenomenon stems from the fact that at the critical phase (null-criticality), 
  the standard Gaussian fluctuations break down. 
  Instead, the intrinsic noise scale of the system is governed by the polynomial decay 
  of the ground state $h_0(x) \sim |x|^{\alpha-d}$ and the self-similarity 
  of the underlying symmetric $\alpha$-stable process, 
  dynamically shifting the base fluctuation scale to $\mathcal{O}(t^{(d-\alpha)/\alpha})$.
\end{remark}

\begin{example}
  \label{ex:ind}
  Assume that $d = 1$ and $1/2 < \alpha < 1$.
  We define measures $\mu_{z}$ and $\nu$ by
  $\mu_{z}(dx) = 1_{[-z,z]}(x) dx$ and $\nu(dx) = 1_{[-1,1]}(x)dx$,
  where $z > 0$ is a parameter.
  Since both $\mu_{z}$ and $\nu$ are bounded and compactly supported,
  they belong to the Green-tight Kato class $\mathcal{K}_{\infty}^{0}$. 
  Let $\beta_{c}$ be the critical coupling constant for the measure $\nu$ 
  and $h_{0}$ the corresponding critical ground state. 
  Let $b_{t}$ be a scaling function with $b_{t}/t \to 0$, and define
  $v_{t} = b_{t}^{\frac{\alpha}{2\alpha - 1}}t^{\frac{\alpha-1}{2\alpha - 1}}$.
  We assume that $v_{t} / \log t \to \infty$, or equivalently,
  $b_{t} / (t^{(1-\alpha)/\alpha} (\log t)^{(2\alpha-1)/\alpha}) \to \infty$.
  Then Proposition \ref{prop:scgf}, together with \eqref{eq:const} and $2^{1-d}\pi^{1-d/2}/\Gamma(d/2) = 1$ for $d = 1$, shows that the scaled cumulant generating function is
  \begin{align}
  \label{eq:12}
    \Lambda(\theta) &=
    \begin{dcases}
      \left( \frac{\alpha \left| \sin{\frac{\pi}{\alpha}} \right| \int_{-z}^{z} h_{0}(x)^{2}dx}{\beta_{c}^{2}\left(\int_{-1}^{1}h_{0} dx\right)^{2}} \right)^{\frac{\alpha}{1 - \alpha}} \theta^{\frac{\alpha}{1 - \alpha}} & \theta > 0, \\
      0 & \theta \le 0.
    \end{dcases}
  \end{align}
  Now we put
  \begin{align}
  \label{eq:13}
  R(z) &:= \left( \frac{\alpha \left| \sin{\frac{\pi}{\alpha}} \right| \int_{-z}^{z} h_{0}(x)^{2}dx}{\beta_{c}^{2}\left(\int_{-1}^{1}h_{0} dx\right)^{2}} \right)^{\frac{\alpha}{1 - \alpha}}.
  \end{align}
  Note that $R(z)$ is the constant $K$ of Proposition \ref{prop:asymp}
  for $\mu = \mu_{z}$. Hence $\Lambda(\theta) = R(z) \theta^{\frac{\alpha}{1 - \alpha}}$ for $\theta > 0$. 
  Then, under the critical polymer measure $\mathbb{P}^{\beta_{c} \nu}_{x,t}$,
  the additive functional $A_{t}^{\mu_{z}} = \int_0^{ t} 1_{[-z,z]}(X_{s}) ds$
  satisfies the fractional moderate deviation principle with speed $v_{t}$ and
  rate function $I(y)$. That is, for any non-degenerate interval $J \subset [0,\infty)$, 
  \begin{align}
  \label{eq:11}
    \lim_{t \to \infty} \frac{1}{v_{t}} \log{\mathbb{P}_{x,t}^{\beta_{c} \nu}
    \left( \frac{A_{t}^{\mu_{z}}}{b_{t}} \in J \right)} = -\inf_{y \in J} I(y), 
  \end{align}
  where for $y \ge 0$, the rate function $I(y)$ is given
  by the Fenchel--Legendre transform
  \begin{align}
  \label{eq:rate}
    I(y) &= \sup_{\theta \in \mathbb{R}} \{ \theta y - \Lambda(\theta) \}
    = \sup_{\theta > 0} \left\{ \theta y - R(z) \theta^{\frac{\alpha}{1-\alpha}} \right\}
    = c_{\ast}(z) y^{\frac{\alpha}{2\alpha - 1}},
  \end{align}
  and $I(y) = \infty$ for $y < 0$.
  Here, the coefficient $c_{\ast}(z) > 0$ is explicitly determined by
  \begin{align}
  \label{eq:coefficient}
    c_{\ast}(z) = D(\alpha) \left( \frac{\beta_{c}^{2} \left( \int_{-1}^{1} h_{0}(x) dx \right)^{2}}
      {\alpha \left| \sin(\pi/\alpha) \right|
        \int_{-z}^{z} h_{0}(x)^{2} dx} \right)^{\frac{\alpha}{2\alpha - 1}},
  \end{align}
  where $D(\alpha)$ is a universal constant depending only on $\alpha$,
  given by
  \begin{align}
  \label{eq:10}
    D(\alpha)
    := \frac{2\alpha - 1}{\alpha}
    \left( \frac{1 - \alpha}{\alpha} \right)^{\frac{1-\alpha}{2\alpha - 1}}
    =  \frac{(2\alpha - 1) (1-\alpha)^{\frac{1-\alpha}{2\alpha-1}}}
    {\alpha^{\frac{\alpha}{2\alpha-1}}}.
  \end{align}
  Note that $D(\alpha)$ is the factor $(p-1) p^{-p/(p-1)}$
  in \eqref{eq:rate-const} with $p = \alpha/(1 - \alpha)$. 
  Now, we consider the localized limit $z \downarrow 0$.
  Since $h_{0}$ is strictly positive and continuous,
  we see from the mean value theorem that
  $\int_{-z}^{z} h_{0}(x)^{2} dx = 2z h_{0}(0)^{2}(1 + o(1))$
  as $z \downarrow 0$.
  Substituting this into \eqref{eq:coefficient},
  we obtain the singular power scaling
  \begin{align}
  \label{eq:asymp}
  c_{\ast}(z) = c_{0} z^{-\frac{\alpha}{2\alpha - 1}} (1 + o(1)) \quad \text{as } z \downarrow 0,
  \end{align}
  where the prefactor $c_{0} > 0$ is given by
  \begin{align}
  \label{eq:14}
    c_{0} = D(\alpha) \left( \frac{\beta_{c}^{2}
    \left( \int_{-1}^{1} h_{0}(x) dx \right)^{2}} {2 \alpha \left| \sin(\pi/\alpha) \right|
    h_{0}(0)^{2}} \right)^{\frac{\alpha}{2\alpha - 1}}.
  \end{align}
  This asymptotic formula \eqref{eq:asymp} reveals that
  the moderate deviation cost for observing a high concentration
  of the additive functional diverges algebraically
  with exponent $-\frac{\alpha}{2\alpha - 1}$ as the observation domain shrinks.
  More precisely, combining \eqref{eq:asymp} and \eqref{eq:rate}, 
  the rate function in the localized limit $z \downarrow 0$ takes
  the scale-invariant form
  \begin{align}
    \label{eq:rate-2}
    \lim_{z \downarrow 0} \frac{I(y)}{(y/z)^{\alpha/(2\alpha-1)}} = c_{0} \quad (y > 0).
  \end{align}
  From this viewpoint,
  the ratio $y/z$ is proportional to the spatial density $y/(2z)$
  of the occupation time in the interval $[-z,z]$.
  Thus, \eqref{eq:rate-2} implies that
  the fractional moderate deviation cost (rate function)
  is essentially governed by this local density.
  Furthermore, the divergence of $c_{\ast}(z)$ reflects the severe probabilistic penalty
  for the particle to spend an anomalous amount of time
  in a shrinking neighborhood of the origin
  under the critically attractive polymer measure.
\end{example}

\section*{Acknowledgements}
The first author was supported by JSPS KAKENHI Grant-in-Aid for Scientific Research (C), Grant Number JP22K03427.

During the preparation of this manuscript, the authors used an AI tool
to obtain feedback on the exposition and potential proof strategies, and to
refine the English expressions. All mathematical arguments, statements, and
references were independently verified by the authors, who assume full
responsibility for the final manuscript.

\end{document}